\documentclass[12pt]{article}

\usepackage{geometry}
\usepackage{amsfonts}
\usepackage{amsmath}
\usepackage{amssymb}
\usepackage{amsthm}
\usepackage{mathrsfs}
\usepackage{stmaryrd}
\usepackage{mathtools}
\usepackage{xfrac}
\usepackage{tikz}
\usepackage{tikz-cd}
\usepackage{enumerate}
\usepackage{tabularx}
\usepackage[hidelinks]{hyperref}
\usepackage{adjustbox}
\usetikzlibrary{arrows.meta,calc,decorations.markings}

\newcommand{\normm}[1]{{\left\vert\kern-0.15ex\left\vert\kern-0.15ex\left\vert#1\right\vert\kern-0.15ex\right\vert\kern-0.15ex\right\vert}}

\newcommand{\wt}{\widetilde}

\newcommand{\inv}{^{-1}}

\newcommand{\du}{\mathrm{d}}

\newcommand{\Z}{\mathbb{Z}}

\newcommand{\R}{\mathbb{R}}

\newcommand{\Q}{\mathbb{Q}}

\newcommand{\T}{\mathbb{T}}

\newcommand{\CO}{\mathcal{O}}

\newcommand{\CJ}{\mathcal{J}}

\newtheorem{theorem}{Theorem}
\newtheorem{lemma}[theorem]{Lemma}
\newtheorem{corollary}[theorem]{Corollary}

\theoremstyle{definition}

\theoremstyle{remark}
\newtheorem*{remark}{Remark}

\title{Meandering Curves of Symplectic Maps}

\author{
    Yunzhe Li\thanks{University of Toronto, \href{mailto:yunzhe.li@utoronto.ca}{\texttt{yunzhe.li@utoronto.ca}}}
    \and
    Yu Xiao\thanks{Central South University, \href{mailto:xy.math@csu.edu.cn}{\texttt{xy.math@csu.edu.cn}}}
}

\begin{document}

\maketitle
	
\begin{abstract}
    We review Sim\'o's construction of meandering invariant curves for exact symplectic \emph{nontwist} maps.
\end{abstract}

Area-preserving maps arise naturally as Poincaré maps of Hamiltonian systems with two degrees of freedom
and therefore provide a fundamental discrete model for studying stability and chaos in Hamiltonian dynamics.

Consider the cylinder $\T \times I$, where $\T := \R/\Z$ and $I \subset \R$ is a nonempty open interval.
By a well-known theorem of Birkhoff, if a $C^1$ exact area-preserving map on $\T \times I$ satisfies the \emph{twist property},
then every noncontractible invariant curve of the map is a Lipschitz graph over the circle $\T$.
In this note, we study the structure of invariant curves when the twist property breaks down.

Recall that a continuous map $F\colon \T \times I \to \T \times \R$ satisfies the \emph{twist property} if, for each fixed $x$, the first coordinate of $F(x,y)$ is strictly monotone in $y$.
For a typical area-preserving map that \emph{fails} to satisfy this property, consider
\begin{equation}\label{eq:nontwist-baby}
    F\colon (x,y) \mapsto (x + \omega + y^2,\ y),
\end{equation}
where $\omega \in \R$ is a fixed frequency.

The main goal of this note is to present a streamlined construction of \emph{meandering curves} for a large class of nontwist maps, including perturbations of the map~\eqref{eq:nontwist-baby}.

A \emph{meandering curve} of an area-preserving map on $\T \times I$ is a noncontractible invariant curve that does \emph{not} project injectively onto $\T$.
Our construction yields the following result.
\begin{theorem}\label{thm:main1}
    There exist real-analytic exact area-preserving maps that are arbitrarily close to the map~\eqref{eq:nontwist-baby} and admit a meandering curve near $\T \times \{0\}$.

    More concretely, consider
    \begin{equation}\label{eq:nontwist-deform}
        F: (x,y) \mapsto (x + \omega + (y + \epsilon V(x))^2,\ y + \epsilon V(x)),
    \end{equation}
    where $V$ is a generic real-analytic function of zero average.
    There is a dense set $\Omega \subset \R$ of Liouvillean frequencies depending on $V$ such that, for every $\omega \in \Omega$,
    the map~\eqref{eq:nontwist-deform} admits a meandering curve near $\T \times \{0\}$ for arbitrarily small~$\epsilon$.
\end{theorem}

\begin{remark}
    The genericity condition in Theorem~\ref{thm:main1} is explicit: in fact, $V$ is only required to be \emph{not} a trigonometric polynomial. 
    Equivalently, $V$ is required to have infinitely many nonzero Fourier coefficient.
\end{remark}

\begin{remark}
    We emphasize that the set $\Omega \subset \R$ of good frenqeucies $\omega$ depends on the choice of $V$.
    The frequency set $\Omega$ is dense in $\R$, but generally \emph{not} generic.
\end{remark}

Section~\ref{sec:results} gives a more technical version of the main result and a proof of Theorem~\ref{thm:main1}.
Our construction closely follows the ideas in the first two sections of Sim\'o's paper~\cite{Sim98}.

Recently, Kaloshin, Koval and Pan~\cite{KKP26} constructed higher-dimensional meandering tori for Hamiltonian systems with two degrees of freedom.
Using tools from Nekhoroshev theory, they proved the abundance of meandering tori for Hamiltonian flows satisfying certain conditions of isoenergetic degeneracy
and constructed meandering tori of arbitrarily high order.

The standard way to relate Hamiltonian flows and symplectic maps is through \emph{suspension}.
A symplectic map on a phase cylinder can always be realized as a Poincaré return map of a Hamiltonian system with two degrees of freedom (see, for example,~\cite{Moser,KP94}).
However, it is unclear whether the suspension Hamiltonian generally satisfies the conditions of isoenergetic degeneracy required by the theorems of Kaloshin, Koval and Pan.
The existence of meandering curves therefore does not follow readily from the analogous results for Hamiltonian flows.
This note is the starting point of a study of meandering curves of nontwist symplectic maps, which complements the work on Hamiltonian flows in~\cite{KKP26}.

\paragraph{Open problem.} An important open problem is to establish the existence of \emph{higher-order meandering curves} for a large class of nontwist symplectic maps.
Roughly speaking, one first straightens a given meandering curve by introducing action-angle coordinates.
An appropriate secondary perturbation of the map may then produce another meandering curve in these coordinates.
In the original coordinates, this gives a second-order meandering curve.
Iterating this procedure may yield infinite-order meandering curves with a fractal-like structure, in contrast to the Lipschitz graphs obtained for twist maps.
This phenomenon has been explored numerically and heuristically in~\cite{Sim98}.

\paragraph{Notations.} Throughout this note, we take the area form on the cylinder $\T \times I$ to be $\du x \wedge \du y$, where $x$ is the coordinate on $\T$ and $y$ is the coordinate on $I$.
In this setting, the terms \emph{symplectic} and \emph{area-preserving} are synonymous, and we use them interchangeably.

\paragraph{Declaration of the use of generative AI.}
A generative A.I. has been used for proofreading, formatting \LaTeX \ source files and making the figures.
Aside from these uses, all contents are created and verified by the authors.

\section{Main results}\label{sec:results}

To state the main results, we use generating functions to define a class of symplectic maps that do not satisfy the twist property.

Recall that a \emph{generating function of the second kind} $S(x, \wt y)$ defines a symplectic transform $(x,y) \mapsto (\wt x, \wt y)$ by the equations
\begin{equation*}
    \wt x = \frac{\partial S}{\partial \wt y} \qquad \text{and} \qquad
    y = \frac{\partial S}{\partial x}.
\end{equation*}
All near-integrable symplectic maps admit a generating function of this form.
See Arnold~\cite{Arn89} for details.

To obtain nontwist maps, consider a generating function of the form
\begin{equation}\label{eq:gen-fun-orig}
    S(x, \wt y; \epsilon) = x \wt y + \omega \wt y + R(\wt y) + \epsilon U(x, \wt y; \epsilon),
\end{equation}
where $\omega \in \R$, $\epsilon$ is a small parameter and $U(x, y; \epsilon)$ is $1$-periodic in $x$.
For sufficiently small $|\epsilon|$, the symplectic map $F$ generated by~\eqref{eq:gen-fun-orig} is well defined on a fixed neighbourhood of $\T \times \{0\}$.
In this neighbourhood, we have
\begin{equation}
    F(x, y) = (\wt x, \wt y) \quad \iff \quad
    \begin{cases}
        \wt x = x + \omega + R'(\wt y) + \epsilon \frac{\partial U}{\partial y}(x, \wt y; \epsilon),\\
        y = \wt y + \epsilon \frac{\partial U}{\partial x}(x, \wt y; \epsilon).
    \end{cases}
\end{equation}
If $R'$ has a local extremum at $y = 0$, then the twist property fails near $\T \times \{0\}$.

\begin{remark}
    When $R(y) = y^3/3$ and $\epsilon = 0$, we recover the nontwist map~\eqref{eq:nontwist-baby}.
\end{remark}

We now give a sufficient condition on the generating function~\eqref{eq:gen-fun-orig} for the existence of \emph{meandering curves}.
The idea is to let the frequency $\omega$ in~\eqref{eq:gen-fun-orig} approach a rational number $p/q$ as $\epsilon \to 0$. More precisely, we set
\[
    \omega = \frac{p}{q} - c\,\epsilon^{2n/(2n+1)}.
\]

\begin{theorem}\label{thm:meandering1}
    Fix coprime integers $p$ and $q$ with $q > 0$, and let $n$ be a positive integer.
    Consider the family of generating functions
    \begin{equation}\label{eq:gen-func-delta}
        S(x, \wt y; \epsilon) = x \wt y + \Big(\frac{p}{q} - c\, \epsilon^{2n/(2n+1)}\Big) \wt y + R(\wt y) + \epsilon\, U(x, \wt y; \epsilon),
    \end{equation}
    where $c$ is a real parameter and $R$ and $U$ are real analytic in all variables.
    Define
    \begin{equation}\label{eq:nu_q}
        \nu_q(x) = \frac{1}{q}\sum_{k = 0}^{q-1} U\Big(x + \frac{k}{q}, 0; 0\Big).
    \end{equation}
    Assume that, for some $b \neq 0$,
    \begin{equation}\label{eq:nontwist}
        R(y) = b y^{2n + 1} + \CO(y^{2n + 2}) \qquad \text{as } y \to 0.
    \end{equation}
    Suppose further that
    \begin{equation}\label{eq:meandering-channel-cond}
        cb > 0 \qquad \text{and} \qquad \frac{4 n |c|}{2n + 1} \bigg| \frac{c}{(2n + 1)b}\bigg|^{\frac{1}{2n}} < \max \nu_q - \min \nu_q.
    \end{equation}
    Then, for sufficiently small $|\epsilon|$, the symplectic map generated by~\eqref{eq:gen-func-delta} has a meandering curve in a neighbourhood of $\T \times \{0\}$.
\end{theorem}

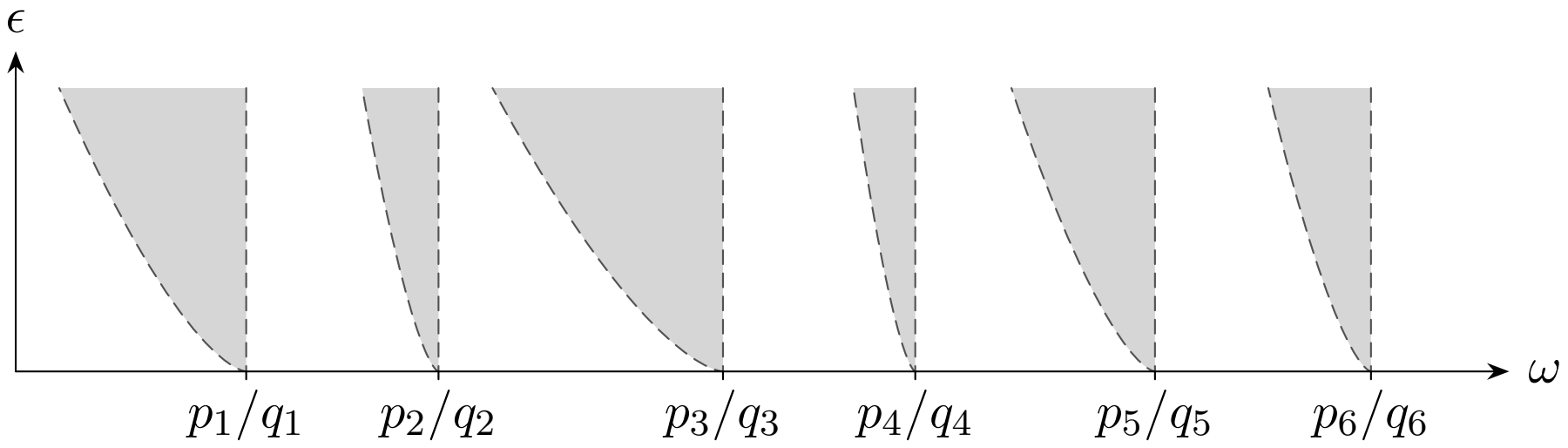
\begin{figure}[htbp]
    \centering
    \begin{tikzpicture}[>=Stealth,line cap=round,font=\small]
        \def\h{2.15}
        \foreach \i/\rpos/\wid in {1/1.75/1.42,2/3.21/0.58,3/5.37/1.75,
                                   4/6.83/0.47,5/8.65/1.09,6/10.29/0.78}{
            \begin{scope}[shift={(\rpos,0)}]
                \path[fill=black!16] (0,0) .. controls (0,0) and ({-\wid/3},0)
                    .. (-\wid,\h) -- (0,\h) -- cycle;
                \draw[black!68,thin,densely dashed] (0,\h) -- (0,0)
                    .. controls (0,0) and ({-\wid/3},0) .. (-\wid,\h);
                \draw (0,0) -- (0,-.06) node[below,inner sep=2pt] {$p_{\i}/q_{\i}$};
            \end{scope}
        }
        \draw[->] (0,0) -- (11.34,0) node[right] {$\omega$};
        \draw[->] (0,0) -- (0,2.43) node[above] {$\epsilon$};
    \end{tikzpicture}
    \caption{An illustration of 
    the set of parameters $(\omega, \epsilon)$ for which 
    the map generated by~\eqref{eq:gen-fun-orig} has a meandering curve for a given $U$. 
    We have assumed $b>0$, $\epsilon>0$ and $n=1$.}
    \label{fig:meander-region}
\end{figure}

Figure~\ref{fig:meander-region} is a schematic illustration of 
the set of parameters $(\omega, \epsilon)$ for which 
the map generated by~\eqref{eq:gen-fun-orig} has a meandering curve
as a consequence of Theorem~\ref{thm:meandering1}.

\begin{remark}
    The proof also shows that the size of the meandering curve is of order $(|\epsilon|(\max \nu_q - \min \nu_q))^{1/(2n+1)}$.
\end{remark}

In Theorem~\ref{thm:meandering1}, the frequency $\omega$ in~\eqref{eq:gen-fun-orig} depends on the parameter~$\epsilon$.
What happens when $\omega$ is fixed?
The following corollary shows that, under an arithmetic condition of Liouville type on $\omega$, the map generated by~\eqref{eq:gen-fun-orig} has a meandering curve for a sequence of $\epsilon$ tending to zero.

\begin{corollary}\label{cor:seq-meandering}
    Let $R(y)$ and $U(x, y; \epsilon)$ be analytic functions satisfying the following conditions.
    \begin{itemize}
        \item For some $n \in \Z_{>0}$ and $b \neq 0$, we have $R(y) = b y^{2n + 1} + \CO(y^{2n + 2})$ as $y \to 0$.
        \item The function $x \mapsto U(x, 0; 0)$ is \emph{not} a trigonometric polynomial.
    \end{itemize}
    Then there is a dense set $\Omega \subset \R$ of Liouvillean numbers with the following property.

    For each $\omega \in \Omega$, there is a sequence $\epsilon_k \to 0$ such that the symplectic map
    defined by the generating function
    \begin{equation}\label{eq:gen-fun-Liou}
        S(x, \wt y; \epsilon_k) = x \wt y + \omega \wt y + R(\wt y) + \epsilon_k U(x, \wt y; \epsilon_k)
    \end{equation}
    has a meandering curve in a neighbourhood of $\T \times \{0\}$.
\end{corollary}

We can now deduce Theorem~\ref{thm:main1} from Corollary~\ref{cor:seq-meandering}.

\begin{proof}[Proof of Theorem~\ref{thm:main1}]
    Choose a real-analytic function $V\colon \T \to \R$ of zero average that is not a trigonometric polynomial.
    Such functions form a generic $G_\delta$ subset of the space of real-analytic functions of zero average.
    Let $U_0$ satisfy $U_0'(x) = -V(x)$.
    Let $\Omega \subset \R$ be the dense set of Liouvillean frequencies obtained by applying Corollary~\ref{cor:seq-meandering} with $U(x,y;\epsilon) = U_0(x)$ and $R(y) = y^3/3$.

    The map~\eqref{eq:nontwist-deform} corresponds to the generating function $x \wt y + \omega \wt y + R(\wt y) + \epsilon U_0(x)$.
    Thus, for each $\omega \in \Omega$, Corollary~\ref{cor:seq-meandering} gives a sequence $\epsilon_k \to 0$ such that, for every $k$, the map generated by~\eqref{eq:gen-fun-Liou} admits a meandering curve near $\T \times \{0\}$, as desired.
\end{proof}

\section{Meandering Hamiltonian flow}\label{sec:meander-ham}

In this section, we give an elementary construction of meandering curves for Hamiltonian flows on a phase cylinder.
Since the level curves of the Hamiltonian are invariant under the flow, their geometry illustrates how meandering curves arise.
To construct meandering curves for a symplectic map, we first approximate its dynamics by a Hamiltonian flow that admits such curves.
We then use KAM theory to show that some of these curves persist under the map.

Earlier work has explained the existence of meandering curves in terms of \emph{saddle reconnection}.
For details, see Sim\'o~\cite{Sim98} and the expository article by Morrison and Wurm~\cite{MW09}.
Here we give a direct topological proof.

\begin{lemma}\label{lem:meadering-topo}
    Let $\mu\colon \R \to \R$ and $\nu\colon \T \to \R$ be nonconstant $C^1$ functions, and define
    \begin{equation}
        K(x,y) := -\mu(y) + \nu(x).
    \end{equation}
    Suppose that $0$ is a regular value of $K$ and that there is a compact interval $I \subset \R$ such that $\mu(I) = \nu(\T)$ and $\mu|_I$ is not monotone.
    Then the level set $\{K = 0\}$ contains a noncontractible curve in $\T \times I$ that is not a graph over $\T$.
\end{lemma}

\begin{proof}
    Since $0$ is a regular value of $K$, the level set $\{K = 0\}$ is a one-dimensional embedded $C^1$ submanifold of $\T \times \R$.
    We first show that one of its connected components is a noncontractible closed curve.
    By compactness of $\T$, we can choose $x_0, x_1 \in \T$ such that
    \begin{equation*}
        \nu(x_0) = \min \nu \qquad \text{and} \qquad \nu(x_1) = \max \nu.
    \end{equation*}
    Write $I = [y_0,y_1]$.
    Replacing $\mu(y)$ by $\mu(-y)$ in the definition of $K$ corresponds to reflecting the level sets of $K$ across $\{y = 0\}$, which does not affect the conclusion.
    Hence we may assume without loss of generality that $\mu(y_0) = \nu(x_0)$ and $\mu(y_1) = \nu(x_1)$.
    Since $0$ is a regular value of $K$, both $\mu'(y_0)$ and $\mu'(y_1)$ are strictly positive.
    Thus, for sufficiently small $\epsilon > 0$, we have $K > 0$ on the circle $\{y = y_0 - \epsilon\}$ and $K < 0$ on the circle $\{y = y_1 + \epsilon\}$.
    It follows that the connected component of $\{K = 0\}$ containing $(x_0, y_0)$ lies in $\T \times [y_0, y_1]$ and is therefore compact.
    This component is thus an embedded closed curve in $\T \times \R$.
    It is the image of a periodic orbit $\gamma\colon [0,T] \to \T \times \R$ of the Hamiltonian flow generated by $K$, with period $T > 0$ and $\gamma(0) = \gamma(T) = (x_0, y_0)$.

    To see that $\gamma$ is noncontractible, first observe that $\{K = 0\}$ intersects $\{x_0\} \times I$ only at $(x_0, y_0)$.
    Otherwise, since $0$ is a regular value of $K$, there would exist $y_* \in (y_0, y_1)$ such that $\mu(y_*) = \min \nu$ and $\mu'(y_*) < 0$.
    For some $\epsilon > 0$, we would then have $\mu(y) < \min \nu$ throughout $(y_*, y_* + \epsilon)$, contradicting $\mu(I) = \nu(\T)$.
    Let $\Pi_1$ and $\Pi_2$ denote the projections onto the $x$- and $y$-coordinates, respectively.
    By the definition of the Hamiltonian vector field, $(\Pi_1 \circ \gamma)'(0) = \mu'(y_0) > 0$.
    By the local degree formula, $\Pi_1 \circ \gamma\colon \R/T\Z \to \T$ has degree~$1$, so $\gamma$ is noncontractible.

    Finally, we show that $\gamma([0,T])$ is not a graph over $\T$.
    Since $\mu|_I$ is not monotone, there exists $\wt y \in (y_0, y_1)$ such that $\mu'(\wt y) < 0$.
    An argument similar to the one above shows that $\{K = 0\}$ intersects $\{x_1\} \times I$ only at $(x_1, y_1)$.
    Thus $\gamma$ passes through $(x_1, y_1)$.
    By the intermediate value theorem, there exists $\wt t \in (0, T)$ such that $(\Pi_2 \circ \gamma)(\wt t) = \wt y$.
    By the definition of the Hamiltonian vector field, $(\Pi_1 \circ \gamma)'(\wt t) = \mu'(\wt y) < 0$, whereas $(\Pi_1 \circ \gamma)'(0) = \mu'(y_0) > 0$.
    This change of sign shows that $\gamma([0,T])$ does not project injectively onto~$\T$ and hence is not a graph.
\end{proof}

We will use the following corollary in the proof of Theorem~\ref{thm:meandering1}.

\begin{corollary}\label{cor:meandering-ham}
    Let $c, b \in \R$ satisfy $cb > 0$, and let $n$ be a positive integer.
    Consider the Hamiltonian
    \begin{equation}
        H(x,y) = -c y + b y^{2n + 1} + \nu(x),
    \end{equation}
    where $\nu\colon \T \to \R$ is a nonconstant $C^1$ function.
    Define
    \begin{equation}
        \beta = \frac{2n |c|}{2n + 1} \bigg| \frac{c}{(2n + 1)b}\bigg|^{\frac{1}{2n}}.
    \end{equation}
    Suppose that $2\beta < \max \nu - \min \nu$.
    Let $h \in \R$ be such that $h - \beta$ and $h + \beta$ both lie in $(\min \nu, \max \nu)$ and are regular values of $\nu$.
    Then the energy level $\{H = h\}$ has a connected component that is a noncontractible curve and is \emph{not} a graph over $\T$.
    Moreover, if $\nu$ is analytic, this curve is analytic and depends analytically on $h$.
\end{corollary}
\begin{proof}
    Fix such an $h$ and set $\mu(y) = h + cy - by^{2n+1}$.
    A direct calculation shows that $\mu$ has exactly two critical values, $h - \beta$ and $h + \beta$, and that $I = \mu\inv([\min \nu, \max \nu])$ is a compact interval.
    The condition $cb > 0$ ensures that $\mu|_I$ is not monotone.
    Now set $K(x,y) = -\mu(y) + \nu(x)$.
    By assumption, $\nu$ and $\mu$ have no critical values in common, so $0$ is a regular value of $K$.
    By Lemma~\ref{lem:meadering-topo}, the level set $\{K = 0\} = \{H = h\}$ contains a noncontractible curve that is not a graph over $\T$.
    Finally, if $\nu$ is analytic, then $K$ depends analytically on $x$, $y$ and $h$.
    By the analytic implicit function theorem, the curve is analytically embedded in the phase cylinder and varies analytically with $h$.
\end{proof}

\section{The construction}\label{sec:construction}

We construct first-order meandering curves for exact symplectic nontwist maps.
Our construction follows Sim\'o~\cite{Sim98}.

\begin{proof}[Proof of Theorem~\ref{thm:meandering1}]
    Let $S(x, \wt y; \epsilon)$ denote the generating function in~\eqref{eq:gen-func-delta}.
    
    \noindent \underline{\emph{Step~1. Approximation by a Hamiltonian flow.}}
    Set $\epsilon = \delta^{2n+1}$. 
    Then $S(x, \wt y; \delta^{2n+1})$ is analytic in $x$, $\wt y$ and $\delta$.
    We start by scaling the $y$-coordinate by $y \mapsto \delta y$.
    This gives the generating function
    \[
        \wt S(x, \wt y; \delta) = \delta^{-1} S(x, \delta \wt y; \delta^{2n+1}).
    \]
    Substituting~\eqref{eq:gen-func-delta} into this expression gives
    \begin{equation}\label{eq:gen-func-new-coord}
        \wt S(x, \wt y; \delta) = x \wt y + \frac{p}{q} \wt y + \delta^{2n} \bigg[ -c \wt y + \frac{R(\delta \wt y)}{\delta^{2n+1}} + U(x, \delta \wt y; \delta^{2n+1})\bigg].
    \end{equation}
    The map generated by $\wt S$ is a small perturbation of the rational rotation $(x, y) \mapsto (x + p/q, y)$.
    The key observation is that we can approximate the perturbation by the time-$\delta^{2n}$ map of a Hamiltonian flow.

    More precisely, consider the Hamiltonian
    \begin{equation}\label{eq:approx-ham}
        H(x, y) = - c y + b y^{2n + 1} + U(x, 0; 0).
    \end{equation}
    By~\eqref{eq:nontwist} and the analyticity of $R$ and $U$, we can rewrite~\eqref{eq:gen-func-new-coord} as
    \begin{equation}\label{eq:gen-func-H}
        \wt S(x, \wt y; \delta) = x \wt y + \frac{p}{q} \wt y + \delta^{2n} H(x, \wt y) + \delta^{2n+1} K(x, \wt y; \delta),
    \end{equation}
    where the remainder $K(x, \wt y; \delta)$ is analytic and uniformly bounded in a neighbourhood of $\{\wt y = 0, \delta = 0\}$.
    Let $F_\delta$ denote the symplectic map generated by~\eqref{eq:gen-func-H}.
    Let $(\phi^H_t)_{t \in \R}$ denote the Hamiltonian flow generated by $H$, and let $\tau_{p/q}\colon (x, y) \mapsto (x + p/q, y)$ denote the rotation by $p/q$.
    From the expression for the Hamiltonian vector field, we obtain
    \begin{equation}
        F_\delta \approx \tau_{p/q} \circ \phi^H_{\delta^{2n}} \qquad \text{as } \delta \to 0,
    \end{equation}
    with an error of $\CO(\delta^{2n+1})$.
    Write $\langle H \rangle_q = q^{-1}\sum_{k=0}^{q-1} H \circ \tau_{p/q}^k$ for the averaged Hamiltonian.
    The Baker--Campbell--Hausdorff expansion gives
    \begin{equation}\label{eq:approx-H}
        F_\delta^q \approx \phi^{\sum_{k=0}^{q-1} H \circ \tau_{p/q}^k}_{\delta^{2n}} = \phi^{q \langle H \rangle_q}_{\delta^{2n}} \qquad \text{as } \delta \to 0,
    \end{equation}
    again with an error of $\CO(\delta^{2n+1})$.
    By the definition of $\nu_q$ in~\eqref{eq:nu_q},
    \begin{equation}\label{eq:avg-H}
        \langle H \rangle_q(x,y) = - c y + b y^{2n + 1} + \nu_q(x).
    \end{equation}

    \noindent \underline{\emph{Step~2. Meandering channels of the Hamiltonian flow.}}
    We apply Corollary~\ref{cor:meandering-ham} to describe the level curves of the averaged Hamiltonian~\eqref{eq:avg-H}.
    Under condition~\eqref{eq:meandering-channel-cond}, 
    the function $\nu_q$ is nonconstant and, by analyticity, has only finitely many critical values.
    Hence there is an open interval $\CJ$ such that every $h \in \CJ$ satisfies the hypotheses of Corollary~\ref{cor:meandering-ham} with $H = \langle H \rangle_q$ and $\nu = \nu_q$.
    For each such $h$, the energy level $\{\langle H \rangle_q = h\}$ has a connected component $C_h$ that is a noncontractible invariant curve of the flow and does not project injectively onto $\T$.
    We call the union $\bigcup_{h \in \CJ} C_h$ a \emph{meandering channel}.

    \noindent \underline{\emph{Step~3. Action-angle coordinates.}}
    We choose coordinates adapted to the flow of $\langle H \rangle_q$.
    By adding a constant to $H$, we may assume that $C_0$ lies in the interior of the meandering channel and that $C_h$ lies in the channel for all sufficiently small $|h|$.
    Let $T(h)$ denote the period of $C_h$ under the flow of $\langle H \rangle_q$.

    Choose a local section $\Sigma \subset \T \times \R$ transverse to $C_0$, and let $\Sigma(h)$ denote the unique point at which $\Sigma$ meets $C_h$.
    Consider the symplectic map
    \begin{equation}\label{eq:energy-time-coord}
        (t, h) \mapsto \phi^{\langle H \rangle_q}_t(\Sigma(h)).
    \end{equation}
    The map~\eqref{eq:energy-time-coord} induces a symplectic diffeomorphism from the cylinder
    \begin{equation}\label{eq:quotient-cylinder}
        (\R \times \CJ)/{\sim}
    \end{equation}
    onto a neighbourhood of $C_0$, where $\CJ$ is a small open interval containing $0$ and $(t,h) \sim (t + T(h),h)$.
    To identify~\eqref{eq:quotient-cylinder} with a standard cylinder, we use the symplectic change of coordinates
    \begin{equation}
        (t, h) \mapsto (\theta, I) := \Big(\frac{t}{T(h)}, \int_0^h T(h') \,\du h'\Big).
    \end{equation}
    In these coordinates, $\langle H \rangle_q$ depends only on $I$, and the flow of $q\langle H \rangle_q$ is given by
    \begin{equation}
        \phi^{q\langle H \rangle_q}_t(\theta, I) = \big(\theta + t \rho(I), I\big), \qquad
        \rho(I) = q\, \frac{\du \langle H \rangle_q}{\du I}(I).
    \end{equation}
    Differentiating $\rho$ with respect to $I$ gives
    \begin{equation}
        \rho'(I) = -q\,\frac{T'(h)}{T(h)^3}, \quad \text{where $h$ is fixed by } I = \int_0^h T(h') \,\du h'.
    \end{equation}
    Since $\langle H \rangle_q$ is independent of $\delta$, so are the action-angle coordinates and the frequency function $\rho$.

    \noindent \underline{\emph{Step~4. Application of the small-twist KAM theorem.}}
    By~\eqref{eq:approx-H}, the time-$q\delta^{2n}$ map of the flow of $\langle H \rangle_q$ approximates $F_\delta^q$ with an error of $\CO(\delta^{2n+1})$ as $\delta \to 0$.
    Thus, in action-angle coordinates, we can write
    \begin{equation}\label{eq:map-in-AA}
        F_\delta^q\colon \begin{pmatrix}
            \theta \\ I
        \end{pmatrix} \mapsto
        \begin{pmatrix}
            \theta + \delta^{2n} \rho(I) + \delta^{2n+1} f(\theta, I; \delta) \\
            I + \delta^{2n+1} g(\theta, I; \delta)
        \end{pmatrix},
    \end{equation}
    where $f$ and $g$ are analytic and uniformly bounded in a fixed neighbourhood of $\{I = 0, \delta = 0\}$.

    To see that $\rho$ is nonconstant, observe that the period $T(h)$ tends to infinity as $C_h$ approaches a hyperbolic closed orbit of the Hamiltonian flow.
    It follows from analyticity that there is an interval on which $|\rho'(I)|$ is bounded away from zero.
    On this interval, the monotonicity of $\rho$ provides the twist required for a \emph{small-twist} KAM theorem.

    More precisely, fix $I_0$ such that $\rho'$ does not vanish in a neighbourhood of $I_0$.
    For all sufficiently small $\delta$, we apply the small-twist KAM theorem of Levi and Moser~\cite[Appendix~A]{LM01} to the exact symplectic map~\eqref{eq:map-in-AA} to obtain a noncontractible invariant curve $C$ with a Diophantine rotation number.
    \footnote{The rotation number clearly cannot be held fixed as $\delta \to 0$.}
    By taking $\delta$ sufficiently small, we can make $C$ arbitrarily close to the circle $\{I = I_0\}$,
    which is an orbit of the flow of $\langle H \rangle_q$ in the meandering channel constructed in Step~2.
    By continuity, $C$ also fails to project injectively onto $\T$ in the original coordinates.
    Since $C$ is noncontractible, it is a meandering curve for $F_\delta^q$.

    \noindent \underline{\emph{Step~5. Invariance under $F_\delta$.}}
    We have constructed a meandering curve $C$ for the $q$-th iterate $F_\delta^q$.
    It remains to prove that $C$ is also invariant under $F_\delta$.
    Write $C' = F_\delta(C)$ and $G = F_\delta^q$.
    Both $C$ and $C'$ are invariant under $G$.
    Since $F_\delta$ preserves area and is exact, $C \cap C' \neq \varnothing$.
    Thus the rotation numbers of $G|_{C'}$ and $G|_C$ coincide, and their common value is Diophantine and hence irrational by Step~4.
    Our goal now is to prove $C = C'$.

    Suppose, for a contradiction, that $C \neq C'$.
    Let $I$ be a connected component of $C \setminus C'$, and let $J \subset C'$ be the unique arc such that $I$ and $J$ together bound a region of finite positive area in $\T \times \R$.
    Denote this region by $B(I)$, as in Figure~\ref{fig:irrational-intersection}.
    By definition, $G(B(I)) = B(G(I))$.

    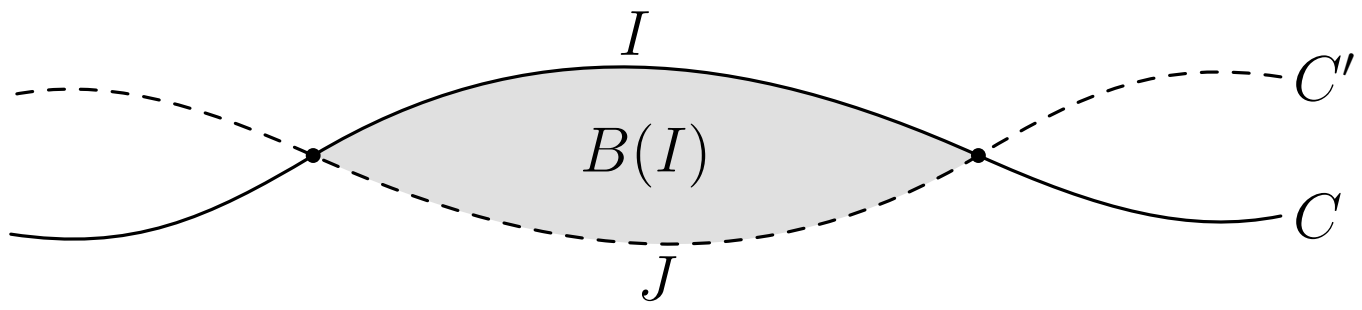
\begin{figure}[htbp]
        \centering
        \setlength{\abovecaptionskip}{4pt}
        \begin{tikzpicture}[y=8mm, semithick, line cap=round, inner sep=2pt]
            \coordinate (A) at (-2.2,0);
            \coordinate (B) at (2.2,0);
            \def\arcI{.. controls (-0.8,1.05) and (0.6,0.9) .. (B)}
            \def\arcJ{.. controls (0.8,-1.05) and (-0.6,-0.9) .. (A)}
            \fill[black!12] (A) \arcI \arcJ -- cycle;
            \draw (-4.2,-0.65) .. controls (-3.4,-0.8) and (-2.9,-0.525) .. (A)
                \arcI node[midway,above] {$I$}
                .. controls (3,-0.45) and (3.6,-0.65) .. (4.2,-0.5) node[right] {$C$};
            \draw[dashed] (4.2,0.65) node[right] {$C'$}
                .. controls (3.4,0.8) and (2.9,0.525) .. (B)
                \arcJ node[midway,below] {$J$}
                .. controls (-3,0.45) and (-3.6,0.65) .. (-4.2,0.5);
            \fill (A) circle (1.4pt) (B) circle (1.4pt);
            \node at (0,0) {$B(I)$};
        \end{tikzpicture}
        \caption{The arcs $I\subset C$ and $J\subset C'$ enclose the region $B(I)$.}
        \label{fig:irrational-intersection}
    \end{figure}

    Both $I$ and $J$ are open arcs.
    The arcs $G^j(I)$ and $G^k(I)$ either coincide or are disjoint for $j \neq k$.
    If $G^j(I) = G^k(I)$, their endpoints are periodic under $G$, contradicting the irrationality of the rotation number.
    Hence $G^j(I) \cap G^k(I) = \varnothing$.
    It follows that either the regions $G^j(B(I))$ and $G^k(B(I))$ are disjoint or one is properly contained in the other.
    Since $G$ preserves area, proper containment is impossible.
    We thus obtain infinitely many pairwise disjoint regions $G^k(B(I))$, $k \in \Z$, all of the same positive area.
    They all lie in a compact annulus containing $C \cup C'$, contradicting the finiteness of its area.
    Therefore $C = C'$, so $C$ is invariant under $F_\delta$.
\end{proof}

Finally, we present the proof of Corollary~\ref{cor:seq-meandering}.

\begin{proof}
    By the assumption on $U$, there is a sequence of positive integers $q_j \to \infty$ such that each $\nu_{q_j}$ is nonconstant.

    For each $j$, choose $c_j$ so that~\eqref{eq:meandering-channel-cond} holds with $c = c_j$ and $q = q_j$.
    By Theorem~\ref{thm:meandering1}, there exists $\eta_j > 0$ such that, for every $p \in \Z$, the $q_j$-th iterate of the map generated by
    \begin{equation}\label{eq:gen-func-delta-seq}
        x \wt y + \Big(\frac{p}{q_j} - c_j\, \epsilon^{2n/(2n+1)}\Big) \wt y + R(\wt y) + \epsilon\, U(x, \wt y; \epsilon)
    \end{equation}
    has a meandering curve whenever $|\epsilon| < \eta_j$.
    To choose $\eta_j$ uniformly in $p$, it suffices to consider the integers $0 \leq p < q_j$
    and take the minimum of the finitely many upper bounds on $|\epsilon|$.
    We may also assume that $\eta_j \to 0$.

    Define
    \begin{equation}
        \Omega := \bigcap_{k \geq 1}\; \bigcup_{j \geq k}\,
        \biggl\{\frac{p}{q_j} - c_j\,\epsilon^{2n/(2n+1)}
        \,\biggm|\, p \in \Z,\ 0 < \epsilon < \eta_j\biggr\}.
    \end{equation}
    We claim that $\Omega$ has the required properties.
    Its density in $\R$ follows from the density of $\Q$.

    Fix $\omega \in \Omega$.
    By the definition of $\Omega$, for each $k \geq 1$ there are integers $j_k \geq k$ and $p_k$ such that
    \begin{equation}\label{eq:rational-approx-to-omega}
        \omega = \frac{p_k}{q_{j_k}} - c_{j_k}\,\epsilon_k^{2n/(2n+1)}
        \qquad \text{for some } 0 < \epsilon_k < \eta_{j_k}.
    \end{equation}
    Setting $\epsilon = \epsilon_k$ in~\eqref{eq:gen-fun-orig} and using~\eqref{eq:rational-approx-to-omega} gives
    \begin{equation}
        S(x, \wt y; \epsilon_k) = x \wt y + \Big(\frac{p_k}{q_{j_k}} - c_{j_k}\,\epsilon_k^{2n/(2n+1)}\Big) \wt y + R(\wt y) + \epsilon_k\, U(x, \wt y; \epsilon_k).
    \end{equation}
    Comparing this expression with~\eqref{eq:gen-func-delta-seq}, we see that the map generated by~\eqref{eq:gen-fun-Liou} has a meandering curve.
    Since $\epsilon_k \to 0$ by construction, this proves the corollary.
\end{proof}

\end{document}